\documentclass[12pt,a4paper]{amsart}
\usepackage[top=2.5cm,bottom=2.5cm,left=2.5cm,right=2.5cm]{geometry}
\usepackage{cases}
\usepackage{graphicx}
\usepackage{amssymb}
\usepackage{mathrsfs}
\usepackage{ulem}
\usepackage{xcolor}

\makeatletter
\@namedef{subjclassname@2020}{%
  \textup{2020} Mathematics Subject Classification}
\makeatother
\newtheorem{theorem}{Theorem}[section]
\newtheorem{corollary}[theorem]{Corollary}
\newtheorem{lemma}[theorem]{Lemma}
\newtheorem{proposition}[theorem]{Proposition}
\newtheorem{definition}[theorem]{Definition}
\newtheorem{remark}{Remark}

\numberwithin{equation}{section}

\theoremstyle{remark}

\numberwithin{equation}{section}

\newcommand{\beqm}{\begin{eqnarray*}}
	\newcommand{\eqm}{\end{eqnarray*}}

\begin{document}
\title[ Toeplitz operators]{Toeplitz operators on Bergman spaces of bounded domains with bounded intrinsic geometry}

\author{Wei Chen*}
\address{Wei Chen: Department of Mathematics, Huzhou Normal University, Huzhou, Zhejiang 313000 China}
\email{chenwei0721@huznu.edu.cn}

\author{Hanxi Ouyang}
\address{Hanxi Ouyang: Department of Mathematics, Huzhou Normal University, Huzhou, Zhejiang 313000 China}
\email{1148166957@qq.com}

\author{Xiaomin Tang}
\address{Xiaomin Tang: Department of Mathematics, Huzhou Normal University, Huzhou, Zhejiang 313000 China}
\email{txm@huznu.edu.cn}
\thanks {Corresponding author*}


\renewcommand{\subjclassname}{2020 Mathematics Subject Classification}

\begin{abstract}
Let $\Omega\subset\mathbb C^n$ be a bounded domain with bounded
intrinsic geometry. For a finite positive Borel measure $\mu$ on
$\Omega$, we characterize the boundedness and compactness of the
Toeplitz operator $T_\mu$ on the Bergman space $A^2(\Omega)$ in
terms of Carleson measure conditions. We also obtain two-sided
estimates for its essential norm and characterize its membership
in the Schatten classes $S_p$, $1\le p<\infty$, in terms of the
Berezin transform and kernel-weighted local masses of $\mu$.
\end{abstract}
\maketitle

\section{Introduction}

Let $\Omega\subset\mathbb C^n$ be a bounded domain.  The space $L^2(\Omega)$ consists of square-integrable measurable functions on $\Omega$, equipped with the norm
$$
\|f\|_{L^2(\Omega)}=\left(\int_\Omega |f(z)|^2dv(z)\right)^{1/2},
$$
where $dv$ is the Lebesgue volume measure on $\Omega$.  Let $H(\Omega)$ denote the space of all holomorphic functions on $\Omega$. The Bergman space $A^2(\Omega)$ is defined by
$$
A^2(\Omega)=L^2(\Omega)\cap H(\Omega)
$$
with the norm inherited from $L^2(\Omega)$. It is a reproducing kernel Hilbert space. We denote its reproducing kernel by $K_{\Omega}:\Omega\times\Omega\rightarrow\mathbb{C}$. For $z\in\Omega$, let
$$
k_z(w)=\frac{K_\Omega(w,z)}{\sqrt{K_\Omega(z,z)}},
$$
be the normalized Bergman kernel. For $r>0$, let $B_\Omega(z,r)$ denote the Bergman metric ball centered at $z$ with radius $r$.

We now introduce the geometric setting of  this paper. The following definition, due to Zimmer \cite{AZ2021}, describes the class of domains with bounded intrinsic geometry.
 \begin{definition}
A domain $\Omega\subset\mathbb{C}^n$ is said to have bounded intrinsic geometry if there exists a complete K$\ddot{\text{a}}$hler metric $g$ on $\Omega$ such that\par
 (i) the metric $g$ has bounded sectional curvature and positive injectivity radius;\par
 (ii) there is a $C^2$-smooth function $\lambda:\Omega\rightarrow\mathbb{R}$ such that the Levi form of $\lambda$ is uniformly bi-Lipschitz to $g$ and $\|\partial\lambda\|_{g}$ is bounded on $\Omega$.
  \end{definition}
The notion of bounded intrinsic geometry is invariant under biholomorphic mappings. This class includes a wide range of domains. Examples include strongly pseudoconvex domains, pseudoconvex finite-type domains in $\mathbb C^2$, and Kobayashi hyperbolic convex
domains or, more generally, Kobayashi hyperbolic
$\mathbb C$-convex domains. Other examples include
bounded homogeneous domains, simply connected domains
admitting complete K\"ahler metrics with pinched
negative sectional curvature, and the images of
Teichm\"uller spaces under Bers embeddings; see
\cite{AZ2021} for details. An important property of
this class is that every domain with bounded intrinsic
geometry is pseudoconvex.

 A finite positive Borel measure $\mu$ on $\Omega$ is called a
Carleson measure for $A^2(\Omega)$ if there exists a constant $C>0$
such that
$$
\int_\Omega |f(z)|^2\,d\mu(z)\le C\|f\|_{A^2(\Omega)}^2,\qquad f\in A^2(\Omega).
$$
It is called a vanishing Carleson measure for $A^2(\Omega)$ if, for every bounded sequence $\{f_k\}\subset A^2(\Omega)$ converging uniformly to $0$ on every
compact subset of $\Omega$, one has
$$
\lim_{k\to\infty}\int_\Omega |f_k(z)|^2\,d\mu(z)=0.
$$
The theory of Carleson measures originated in Carleson's work on the Corona problem \cite{Carleson}. It later became an important subject in the study of function spaces and operator theory. In particular, Carleson measures for Bergman spaces have been extensively studied. Early contributions in this direction were made by Hastings \cite{WWH1975} and by Oleinik and Pavlov \cite{VL1978,OP1974}. Subsequent developments established characterizations  of Carleson measures on various domains, including the unit ball \cite{JA1982,DW2007}, strongly pseudoconvex domains \cite{MJ2012,MA2011,ZH2016}, and finite-type domains \cite{LH2024}. More recently, similar questions have been investigated on bounded domains in $\mathbb{C}^n$ with bounded intrinsic geometry \cite{ChenCarleson, Zhang2026}. A central theme in this theory is to characterize (vanishing) Carleson  measures in terms of geometric quantities associated with the underlying domain. Such geometric characterizations provide a useful tool in studying the boundedness and compactness of operators on Bergman spaces.

Carleson measures are closely connected with Toeplitz operators. Let $\mu$ be a finite positive Borel measure on $\Omega$. The Toeplitz operator with symbol $\mu$ is  formally defined by
$$
T_\mu f(z)=\int_\Omega K_\Omega(z,w)f(w)d\mu(w).
$$
If $\mu=\varphi dv$, this definition reduces to the Toeplitz operator with function symbol $\phi$. Allowing a measure as symbol makes it possible to include singular symbols and leads naturally to Carleson
embedding problems.

For a positive measure symbol, the quadratic form associated with
$T_\mu$ is
$$
\langle T_\mu f,f\rangle=\int_\Omega |f(z)|^2\,d\mu(z),
$$
whenever the operator is well defined. Thus the boundedness (compactness) of $T_\mu$ is naturally related to the (vanishing) Carleson measure property of $\mu$. This connection has been studied in several classical settings, including the unit ball and strongly pseudoconvex domains; see \cite{MJ2012,HT2007,LL1995}.

 The Berezin transform of $\mu$ is defined by
$$
\mathcal B_\mu(z)=\int_\Omega |k_z(w)|^2\,d\mu(w).
$$
Besides the Berezin transform, we shall use the kernel-weighted local mass
$$
\widehat{\mu}_r(z)=\int_{B_\Omega(z,r)}K_\Omega(w,w)\,d\mu(w).
$$
The Berezin transform has been widely used in the study of compactness for Toeplitz operators. A well known result in this direction was obtained by Axler and Zheng \cite{AxlerZheng1998}, who characterized the compactness of a large class of operators on the Bergman space of the unit disk in terms of the boundary behavior of the Berezin transform. Further results on Berezin transforms and operator approximation were later obtained by Su\'arez \cite{Suarez2005}.

The study of compactness naturally leads to the question of how far a bounded operator is from being compact. This leads us to the notion of the essential norm. For a bounded operator $T$ on $A^2(\Omega)$, its essential norm is defined by
$$
\|T\|_e=\inf\{\|T-K\|:K\text{ is compact on }A^2(\Omega)\}.
$$
For Toeplitz operators with positive symbols, the essential norm is often related to the behavior of the symbol near the boundary. In classical settings, it can often be estimated in terms of local averages of the measure or the Berezin transform. Several authors have studied essential norm estimates for Toeplitz operators in different settings. We refer to \cite{Luo15,Suarez2007,YY24} for related results.  More recently,  Huang and Cao \cite{HC25} studied the essential norms of Toeplitz operators between Bergman spaces induced by doubling weights. These studies show that the essential norm provides a useful tool for measuring how far a Toeplitz operator is from being compact.

Beyond compactness and essential norm estimates, another important question is whether a compact operator belongs to a Schatten class. Schatten classes provide a more detailed description of compact operators in terms of their singular values. For $0<p<\infty$, a compact operator $T$ on a Hilbert space belongs to the Schatten class $\mathcal{S}_p$ if its sequence of singular values belongs to $\ell^p$. The study of Schatten class Toeplitz operators on Bergman spaces traces back to Luecking's work \cite{Luecking1987}, where he obtained fundamental criteria for positive Toeplitz operators to belong to trace ideals. Related results on strongly pseudoconvex domains were established by Li and Luecking \cite{LL1995}. For weighted Bergman spaces on the unit ball, Zhu \cite{Zhu2007} gave characterizations in terms of averaging functions, lattice conditions, and the Berezin transform. These results show that Schatten class membership is closely related to the local distribution of the measure and the geometry of the underlying domain.

The aim of this paper is to further study these problems from the viewpoint of operator theory. We consider Toeplitz operators $T_\mu$ with finite positive Borel measure symbols on bounded domains with bounded intrinsic geometry. Based on the Carleson measure theory developed in \cite{ChenCarleson}, we first study the boundedness and compactness of $T_\mu$. We then obtain characterizations of their essential norms and Schatten class membership. In particular, we focus on the role of the Berezin transform, kernel-weighted local masses, and Bergman lattices in describing these operator
properties. Our approach is based mainly on estimates for the Bergman kernel and the Bergman metric. It does not require explicit formulas for the Bergman kernel or special descriptions of the boundary. Thus, our results apply to a broad class of domains, including domains beyond the classical unit ball and strongly pseudoconvex domains.

The rest of the paper is organized as follows. In Section 2, we recall the basic properties of bounded domains with bounded intrinsic geometry, together with the Bergman kernel estimates, Bergman lattices, and the relevant Carleson measure characterizations. In Section 3, we study boundedness and compactness of Toeplitz operators with positive measure symbols. Section 4 is devoted to the essential norm. In Section 5, we investigate Schatten class Toeplitz operators, the Berezin transform, and the trace class case. Throughout the paper, $C$ denotes a positive constant that may change from line to line and is independent of the functions under consideration. For two nonnegative quantities $A$ and $B$, we write $A\lesssim B$ if
$A\le CB$ for some constant $C>0$. We write $A\asymp B$ if $C^{-1}A\le B\le CA$ for some constant $C>0$.

 \section{Preliminaries}

In this section, we collect some preliminary results that will be needed later. We assume that $\Omega\subset\mathbb C^n$ is a bounded domain with bounded intrinsic geometry.

Let $K_\Omega$ and $g_\Omega$ denote the Bergman kernel and the Bergman metric of $\Omega$, respectively. By Zimmer's results in \cite{Az2023}, the Bergman metric $g_\Omega$ is complete, has bounded sectional curvature, and has positive injectivity radius. In particular, its Ricci curvature is bounded from below. We denote by $d_\Omega$ the distance induced by $g_\Omega$. For $w\in\Omega$ and $r>0$, let
$$
B_\Omega(w,r)=\{z\in\Omega:d_\Omega(z,w)<r\}
$$
denote the Bergman ball centered at $w$ with radius $r$. For a real-valued $C^2$ function $f$ on $\Omega$, the Levi form
of $f$ is given by
$$
\mathcal L(f)
=
\sum_{j,k=1}^n
\frac{\partial^2 f}{\partial z_j\partial\overline z_k}
\,dz_j\otimes d\overline z_k.
$$
Recall that $f$ is plurisubharmonic if $\mathcal L(f)\ge0$ and that
$$
g_\Omega=\mathcal L\bigl(\log K_\Omega(z,z)\bigr).
$$
Given a $1$-form $\alpha$ on $\Omega$ and a Hermitian
pseudo-metric $h$, we define
$$
\|\alpha_z\|_h
=
\sup\left\{
|\alpha_z(X)|:X\in\mathbb C^n,\ h_z(X,X)\le1
\right\}.
$$
A real-valued $C^2$ plurisubharmonic function $\lambda$ on
$\Omega$ is said to have self-bounded gradient if
$\|\partial\lambda\|_{\mathcal L(\lambda)}$ is bounded on $\Omega$.

We first recall two estimates due to Zimmer \cite{Az2023}
concerning the Bergman kernel and the Bergman metric on
domains with bounded intrinsic geometry.

\begin{lemma}[\cite{Az2023}]\label{le4}
There exist constants $r_0>0$ and $C>1$ such that
\begin{equation}\label{22}
\frac{1}{C}K_\Omega(z,z)K_\Omega(w,w)
\le |K_\Omega(z,w)|^2
\le C K_\Omega(z,z)K_\Omega(w,w)
\end{equation}
for all $w\in\Omega$ and $z\in B_\Omega(w,r_0)$.
\end{lemma}

\begin{lemma}[\cite{Az2023}]\label{le1}
For each $0<r<r_0$, there exists a constant $C_r>0$ such that
$$
u(z)\le C_r K_\Omega(z,z)
\int_{B_\Omega(z,r)}u(w)\,dv(w)
$$
for all $z\in\Omega$ and all nonnegative functions $u$ on
$\Omega$ for which $\log u$ is plurisubharmonic.
\end{lemma}

The following two lemmas will be used in the study of compact
Toeplitz operators and their essential norms.

\begin{lemma}[\cite{ChenCarleson}]\label{11}
Let $\{f_n\}$ be a sequence in $A^2(\Omega)$. Then the following
conditions are equivalent:
\begin{enumerate}
\item[(1)] $f_n\to0$ weakly in $A^2(\Omega)$ as $n\to\infty$;

\item[(2)] $\{f_n\}$ is bounded in $A^2(\Omega)$ and
$f_n(z)\to0$ for every $z\in\Omega$ as $n\to\infty$;

\item[(3)] $\{f_n\}$ is bounded in $A^2(\Omega)$ and
$f_n\to0$ uniformly on compact subsets of $\Omega$ as
$n\to\infty$.
\end{enumerate}
\end{lemma}

\begin{lemma}[\cite{ChenCarleson}]\label{202609}
The normalized Bergman kernels $k_z$ converge to zero uniformly
on compact subsets of $\Omega$ as $z\to\partial\Omega$.
In particular, $k_z\to0$ weakly in $A^2(\Omega)$ as
$z\to\partial\Omega$.
\end{lemma}

We will also need the following covering lemma. A sequence satisfying the conditions in Lemma \ref{le2}
will be called an $r$-lattice in $\Omega$.

\begin{lemma}[\cite{ChenCarleson}]\label{le2}
For every $r>0$, there exists a sequence
$\{a_k\}_{k\ge1}$ in $\Omega$ with the following properties:
\begin{enumerate}
\item[(1)]
$\displaystyle\Omega=\bigcup_{k\ge1}B_\Omega(a_k,r)$;

\item[(2)]
$B_\Omega(a_k,r/2)\cap B_\Omega(a_l,r/2)=\emptyset$
whenever $k\ne l$;

\item[(3)]
There exists a positive integer $N_r$, depending only on $\Omega$ and $r$, such that every point of $\Omega$ belongs
to at most $N_r$ of the balls $B_\Omega(a_k,2r)$.
\end{enumerate}
\end{lemma}

We conclude this section with a characterization of Carleson
and vanishing Carleson measures on $A^2(\Omega)$ established
in \cite{ChenCarleson}. This result will play an important role
in the subsequent study of Toeplitz operators.

\begin{theorem}[\cite{ChenCarleson}]\label{thm:geometric-input}
Let $\mu$ be a finite positive Borel measure on $\Omega$. Then, for each sufficiently small $r>0$, the following
statements hold:
\begin{enumerate}
\item[(1)] The following conditions are equivalent:
\begin{enumerate}
\item[(i)]
$\mu$ is a Carleson measure for $A^2(\Omega)$;

\item[(ii)]
$\mathcal B_\mu\in L^\infty(\Omega)$;

\item[(iii)]
$\widehat\mu_r\in L^\infty(\Omega)$;

\item[(iv)]
$\{\widehat\mu_r(a_k)\}_{k\ge1}\in\ell^\infty$
for some (and hence every) $r$-lattice
$\{a_k\}_{k\ge1}$ in $\Omega$.
\end{enumerate}

\item[(2)] The following conditions are equivalent:
\begin{enumerate}
\item[(i)]
$\mu$ is a vanishing Carleson measure for $A^2(\Omega)$;

\item[(ii)]
$\mathcal B_\mu(z)\to0$ as $z\to\partial\Omega$;

\item[(iii)]
$\widehat\mu_r(z)\to0$ as $z\to\partial\Omega$;

\item[(iv)]
$\widehat\mu_r(a_k)\to0$ as $k\to\infty$
for some (and hence every) $r$-lattice
$\{a_k\}_{k\ge1}$ in $\Omega$.
\end{enumerate}
\end{enumerate}
\end{theorem}

\section{Toeplitz operators: boundedness and compactness}

In this section, we characterize the boundedness and compactness of Toeplitz operators induced by positive Borel measures on
$\Omega$. We begin with a quantitative estimate for Carleson measures, which will also be useful in the subsequent sections.

\begin{proposition}\label{lem:quant-carleson}
For each sufficiently small $r>0$ and every finite positive Borel measure
$\mu$ on $\Omega$,
\begin{equation*}\label{eq:quant-carleson}
\int_\Omega |f(z)|^2\,d\mu(z)\le N_r C_r\left(\sup_{z\in\Omega}\widehat{\mu}_r(z)\right)\|f\|_{A^2(\Omega)}^2,\qquad f\in A^2(\Omega).
\end{equation*}
The constants $C_r$ and $N_r$  are defined in Lemma \ref{le1} and Lemma \ref{le2}, respectively.
\end{proposition}

\begin{proof}
Fix a sufficiently small $r>0$ and an $r$-lattice $\{a_j\}_{j\ge1}$ in $\Omega$.  Since
$$
\Omega=\bigcup_{j\ge1}B_\Omega(a_j,r),
$$
we have
$$
\int_\Omega |f(z)|^2\,d\mu(z)
\le
\sum_{j\ge1}
\int_{B_\Omega(a_j,r)}|f(z)|^2\,d\mu(z).
$$
For each $z\in B_\Omega(a_j,r)$, the triangle inequality gives $B_\Omega(z,r)\subset B_\Omega(a_j,2r).$
Thus, by Lemma \ref{le1}, we get
\begin{align*}
|f(z)|^2
&\leq C_r
K_\Omega(z,z)
\int_{B_\Omega(z,r)}|f(w)|^2\,dv(w)\\
&\le C_r
K_\Omega(z,z)
\int_{B_\Omega(a_j,2r)}|f(w)|^2\,dv(w)
\end{align*}
for every $z\in B_\Omega(a_j,r)$. Integrating both sides with respect to $\mu$ over
$B_\Omega(a_j,r)$, we obtain
\begin{align*}
\int_{B_\Omega(a_j,r)}|f(z)|^2\,d\mu(z)
&\leq C_r
\left(\int_{B_\Omega(a_j,r)}
K_\Omega(z,z)\,d\mu(z)\right)
\int_{B_\Omega(a_j,2r)}|f(w)|^2\,dv(w)\\
&= C_r
\widehat{\mu}_r(a_j)
\int_{B_\Omega(a_j,2r)}|f(w)|^2\,dv(w).
\end{align*}
It follows from Tonelli's theorem and Lemma \ref{le2} that
\begin{align*}
\int_\Omega |f(z)|^2\,d\mu(z)
&\leq C_r
\sum_{j\ge1}\widehat{\mu}_r(a_j)
\int_{B_\Omega(a_j,2r)}|f(w)|^2\,dv(w)\\
&\le C_r
\left(\sup_{j\ge1}\widehat{\mu}_r(a_j)\right)
\sum_{j\ge1}
\int_{B_\Omega(a_j,2r)}|f(w)|^2\,dv(w)\\
&= C_r
\left(\sup_{j\ge1}\widehat{\mu}_r(a_j)\right)
\int_\Omega |f(w)|^2
\sum_{j\ge1}\mathbf{1}_{B_\Omega(a_j,2r)}(w)\,dv(w)\\
&\leq N_r C_r
\left(\sup_{j\ge1}\widehat{\mu}_r(a_j)\right)
\|f\|_{A^2(\Omega)}^2\\
&\le N_r C_r
\left(\sup_{z\in\Omega}\widehat{\mu}_r(z)\right)
\|f\|_{A^2(\Omega)}^2.
\end{align*}
This completes the proof.
\end{proof}

We are now in a position to characterize the boundedness of
Toeplitz operators on $A^2(\Omega)$.

\begin{theorem}\label{thm:bounded}
Let $\mu$ be a finite positive Borel measure on $\Omega$.
Then $T_\mu$ is bounded on $A^2(\Omega)$ if and only if
$\mu$ is a Carleson measure for $A^2(\Omega)$.
\end{theorem}

\begin{proof}
Suppose first that $\mu$ is a Carleson measure for
$A^2(\Omega)$. Then there exists a constant $C_\mu>0$
such that
\begin{equation}\label{eq:Carleson-embedding}
\int_\Omega |f(w)|^2\,d\mu(w)
\le C_\mu\|f\|_{A^2(\Omega)}^2,
\qquad f\in A^2(\Omega).
\end{equation}
For $f,h\in A^2(\Omega)$, it follows from the
Cauchy--Schwarz inequality and \eqref{eq:Carleson-embedding}
that
\begin{align*}
\left|\int_\Omega f(w)\overline{h(w)}\,d\mu(w)\right|
&\le
\left(\int_\Omega |f(w)|^2\,d\mu(w)\right)^{1/2}
\left(\int_\Omega |h(w)|^2\,d\mu(w)\right)^{1/2}\\
&\le
C_\mu\|f\|_{A^2(\Omega)}\|h\|_{A^2(\Omega)}.
\end{align*}
Thus, the sesquilinear form
$$
(f,h)\longmapsto
\int_\Omega f(w)\overline{h(w)}\,d\mu(w)
$$
is bounded on $A^2(\Omega)\times A^2(\Omega)$.
By the Riesz representation theorem, there exists a unique
bounded operator $T$ on $A^2(\Omega)$ such that
\begin{equation}\label{eq:Toeplitz-form}
\langle Tf,h\rangle_{A^2(\Omega)}
=
\int_\Omega f(w)\overline{h(w)}\,d\mu(w),
\qquad f,h\in A^2(\Omega).
\end{equation}
Moreover, we have $\|T\|\le C_\mu.$ Next we claim that $T=T_\mu$. Indeed, for each $z\in\Omega$,
the function $K_\Omega(\cdot,z)$ belongs to $A^2(\Omega)$
and satisfies
$$
\|K_\Omega(\cdot,z)\|_{A^2(\Omega)}^2
=K_\Omega(z,z).
$$
By the Cauchy--Schwarz inequality and \eqref{eq:Carleson-embedding}, we obtain
\begin{align*}
\int_\Omega |K_\Omega(z,w)f(w)|\,d\mu(w)
&\le
\left(\int_\Omega |K_\Omega(w,z)|^2\,d\mu(w)\right)^{1/2}
\left(\int_\Omega |f(w)|^2\,d\mu(w)\right)^{1/2}\\
&\le
C_\mu K_\Omega(z,z)^{1/2}\|f\|_{A^2(\Omega)}
<\infty.
\end{align*}
Taking $h=K_\Omega(\cdot,z)$ in
\eqref{eq:Toeplitz-form} and using the reproducing
property of the Bergman kernel, we obtain
\begin{align*}
Tf(z)
&=\langle Tf,K_\Omega(\cdot,z)\rangle_{A^2(\Omega)}\\
&=\int_\Omega f(w)\overline{K_\Omega(w,z)}\,d\mu(w)\\
&=\int_\Omega K_\Omega(z,w)f(w)\,d\mu(w)\\
&=T_\mu f(z).
\end{align*}
Hence, $T_\mu=T$ is bounded on $A^2(\Omega)$.

Conversely, suppose that $T_\mu$ is bounded on $A^2(\Omega)$.
For each $z\in\Omega$, the reproducing property gives
\begin{align*}
\langle T_\mu k_z,k_z\rangle_{A^2(\Omega)}&=\frac{T_\mu k_z(z)}{K_\Omega(z,z)^{1/2}}=\int_\Omega
\frac{|K_\Omega(z,w)|^2}{K_\Omega(z,z)}\,d\mu(w)\\
&=\int_\Omega |k_z(w)|^2\,d\mu(w)=\mathcal B_\mu(z).
\end{align*}
Since $\|k_z\|_{A^2(\Omega)}=1$, we have
$$
\mathcal B_\mu(z)
=
\langle T_\mu k_z,k_z\rangle_{A^2(\Omega)}
\le\|T_\mu\|<\infty,
\qquad z\in\Omega.
$$
This implies $\mathcal B_{\mu}\in L^{\infty}(\Omega)$. By Theorem \ref{thm:geometric-input}, $\mu$ is a Carleson
measure for $A^2(\Omega)$. The proof is complete.
\end{proof}

\begin{remark}
Suppose that $\mu$ is a Carleson measure for $A^2(\Omega)$.
It follows from \eqref{eq:Toeplitz-form} that
$$
\langle T_\mu f,f\rangle_{A^2(\Omega)}
=
\int_\Omega |f(z)|^2\,d\mu(z)\ge0,
\qquad f\in A^2(\Omega).
$$
Thus, $T_\mu$ is a positive operator. In particular,
$$
\|T_\mu\|
=
\sup_{\|f\|_{A^2(\Omega)}=1}
\langle T_\mu f,f\rangle_{A^2(\Omega)}
=
\sup_{\|f\|_{A^2(\Omega)}=1}
\int_\Omega |f(z)|^2\,d\mu(z).
$$
For each sufficiently small $r>0$, it follows from \eqref{22} that
$$
|k_z(w)|^2\asymp K_\Omega(w,w),
\qquad w\in B_\Omega(z,r).
$$
Then we have
\begin{align*}
\widehat{\mu}_r(z)=\int_{B_\Omega(z,r)}K_\Omega(w,w)\,d\mu(w)\lesssim
\int_{B_\Omega(z,r)}|k_z(w)|^2\,d\mu(w)\le\mathcal B_\mu(z).
\end{align*}
By Proposition \ref{lem:quant-carleson} and the proof of
Theorem \ref{thm:bounded}, we have
$$
\|T_\mu\|
\lesssim
\sup_{z\in\Omega}\widehat{\mu}_r(z)
\lesssim
\sup_{z\in\Omega}\mathcal B_\mu(z)
\le\|T_\mu\|.
$$
Therefore, for each sufficiently small $r>0$,
\begin{equation}\label{eq:norm-identity}
\|T_\mu\|
=
\sup_{\|f\|_{A^2(\Omega)}=1}
\int_\Omega |f(z)|^2\,d\mu(z)
\asymp
\sup_{z\in\Omega}\widehat{\mu}_r(z)
\asymp
\sup_{z\in\Omega}\mathcal B_\mu(z).
\end{equation}
The constants involved are independent of $\mu$.
\end{remark}

We next turn to the compactness of Toeplitz operators.

\begin{theorem}\label{thm:compact}
Let $\mu$ be a finite positive Borel measure on $\Omega$.
Then $T_\mu$ is compact on $A^2(\Omega)$ if and only if
$\mu$ is a vanishing Carleson measure for $A^2(\Omega)$.
\end{theorem}

\begin{proof}
Suppose first that $T_\mu$ is compact on $A^2(\Omega)$. By Lemma \ref{202609}, the normalized Bergman kernels $k_z$
converge weakly to zero in $A^2(\Omega)$ as $z\to\partial\Omega$. The compactness of $T_\mu$ therefore
implies that
$$
\lim_{z\to\partial\Omega}\|T_\mu k_z\|_{A^2(\Omega)}=0.
$$
Since $T_\mu$ is bounded, it follows from Theorem \ref{thm:bounded} that $\mu$ is a Carleson measure for $A^2(\Omega)$. Using \eqref{eq:Toeplitz-form} and the Cauchy--Schwarz inequality, we obtain
\begin{align*}
\mathcal B_\mu(z)
&=\int_\Omega |k_z(w)|^2\,d\mu(w)=\langle T_\mu k_z,k_z\rangle_{A^2(\Omega)}\\
&\le\|T_\mu k_z\|_{A^2(\Omega)}\|k_z\|_{A^2(\Omega)}=\|T_\mu k_z\|_{A^2(\Omega)}.
\end{align*}
Hence, we have $\lim_{z\to\partial\Omega}\mathcal B_\mu(z)=0.$
By Theorem \ref{thm:geometric-input}, $\mu$ is a vanishing
Carleson measure for $A^2(\Omega)$.

Conversely, suppose that $\mu$ is a vanishing Carleson measure for $A^2(\Omega)$. Since every vanishing Carleson measure is a Carleson measure by Theorem \ref{thm:geometric-input}, it follows from Theorem \ref{thm:bounded} that $T_\mu$ is bounded on $A^2(\Omega)$. Let $\{f_n\}$ be a sequence in $A^2(\Omega)$ converging weakly to zero. By Lemma \ref{11}, the sequence $\{f_n\}$ is bounded in $A^2(\Omega)$ and converges to zero uniformly on compact subsets of $\Omega$. Since $\mu$ is a vanishing
Carleson measure, we have
\begin{equation}\label{eq:vanishing-carleson-fn}
\lim_{n\to\infty}
\int_\Omega |f_n(z)|^2\,d\mu(z)=0.
\end{equation}
By \eqref{eq:Toeplitz-form} and the Cauchy--Schwarz inequality,
\begin{align*}
\|T_\mu f_n\|_{A^2(\Omega)}
&=
\sup_{\|h\|_{A^2(\Omega)}\le1}
|\langle T_\mu f_n,h\rangle_{A^2(\Omega)}|\\
&=
\sup_{\|h\|_{A^2(\Omega)}\le1}
\left|\int_\Omega f_n(z)\overline{h(z)}\,d\mu(z)\right|\\
&\le
\left(\int_\Omega |f_n(z)|^2\,d\mu(z)\right)^{1/2}
\sup_{\|h\|_{A^2(\Omega)}\le1}
\left(\int_\Omega |h(z)|^2\,d\mu(z)\right)^{1/2}\\
&\le
C_\mu^{1/2}
\left(\int_\Omega |f_n(z)|^2\,d\mu(z)\right)^{1/2},
\end{align*}
where $C_\mu$ is the constant in
\eqref{eq:Carleson-embedding}.
It follows from \eqref{eq:vanishing-carleson-fn} that
$$
\lim_{n\to\infty}\|T_\mu f_n\|_{A^2(\Omega)}=0.
$$
Thus, $T_\mu$ is compact on $A^2(\Omega)$.
\end{proof}

\section{The essential norm}\label{sec:essential}

In this section, we estimate the essential norm of a bounded
Toeplitz operator in terms of the boundary behavior of its
Berezin transform and the function $\widehat{\mu}_r$.
Recall that the essential norm of a bounded operator $T$
on $A^2(\Omega)$ is defined by
$$
\|T\|_e
=
\inf\{\|T-K\|:K\text{ is compact on }A^2(\Omega)\}.
$$

\begin{theorem}\label{thm:essential}
Let $\mu$ be a finite positive Carleson measure for $A^2(\Omega)$. Then, for each sufficiently small $r>0$,
\begin{equation*}\label{eq:essential-main}
\|T_\mu\|_e
\asymp
\limsup_{z\to\partial\Omega}\widehat{\mu}_r(z)
\asymp
\limsup_{z\to\partial\Omega}\mathcal B_\mu(z).
\end{equation*}
The constants involved depend only on $\Omega$ and $r$.
\end{theorem}

\begin{proof}
Fix a sufficiently small $r>0$ and let $K$ be an arbitrary
compact operator on $A^2(\Omega)$. Recall that
$\|k_z\|_{A^2(\Omega)}=1$ for every $z\in\Omega$.
By \eqref{eq:Toeplitz-form} and the Cauchy--Schwarz
inequality, we have
\begin{align*}
0\le\mathcal B_\mu(z)
&=
\left|\langle T_\mu k_z,k_z\rangle_{A^2(\Omega)}\right|\\
&\le
\left|\langle(T_\mu-K)k_z,k_z\rangle_{A^2(\Omega)}\right|
+
\left|\langle Kk_z,k_z\rangle_{A^2(\Omega)}\right|\\
&\le
\|T_\mu-K\|+\|Kk_z\|_{A^2(\Omega)}.
\end{align*}
By Lemma \ref{202609}, the normalized Bergman kernels
$k_z$ converge weakly to zero in $A^2(\Omega)$ as
$z\to\partial\Omega$. Since $K$ is compact, we have
$$
\lim_{z\to\partial\Omega}\|Kk_z\|_{A^2(\Omega)}=0.
$$
Hence, we have
$$
\limsup_{z\to\partial\Omega}\mathcal B_\mu(z)
\le\|T_\mu-K\|.
$$
Taking the infimum over all compact operators $K$ on
$A^2(\Omega)$, we obtain
\begin{equation}\label{eq:ess-berezin-low}
\limsup_{z\to\partial\Omega}\mathcal B_\mu(z)
\le\|T_\mu\|_e.
\end{equation}
On the other hand, it follows from \eqref{22} that
$$
|k_z(w)|^2\asymp K_\Omega(w,w),
\qquad w\in B_\Omega(z,r).
$$
Hence, we have
\begin{align*}
\widehat{\mu}_r(z)
=\int_{B_\Omega(z,r)}K_\Omega(w,w)\,d\mu(w)\lesssim
\int_{B_\Omega(z,r)}|k_z(w)|^2\,d\mu(w)\le\mathcal B_\mu(z).
\end{align*}
It follows that
\begin{equation}\label{eq:ess-local-low}
\limsup_{z\to\partial\Omega}\widehat{\mu}_r(z)
\lesssim
\limsup_{z\to\partial\Omega}\mathcal B_\mu(z)\leq \|T_\mu\|_e.
\end{equation}
We now prove the reverse estimate. Fix a point $o\in\Omega$. For $R>r$, set
$$
D_R=B_\Omega(o,R),\qquad
\mu_R=\mathbf{1}_{D_R}\mu,\qquad
\nu_R=\mathbf{1}_{\Omega\setminus D_R}\mu.
$$
Since the Bergman metric on $\Omega$ is complete, the Hopf--Rinow theorem implies that $\overline{D_R}$ is a
compact subset of $\Omega$. Moreover, we have
$$
0\le\mu_R\le\mu,\qquad 0\le\nu_R\le\mu,
$$
so both $\mu_R$ and $\nu_R$ are Carleson measures for $A^2(\Omega)$.

Let $\{f_j\}$ be a bounded sequence in $A^2(\Omega)$ converging to zero uniformly on compact subsets of $\Omega$.
Since $\overline{D_R}$ is compact in $\Omega$, we have
$$
\int_\Omega |f_j(w)|^2\,d\mu_R(w)
\le
\mu(D_R)\sup_{w\in\overline{D_R}}|f_j(w)|^2
\longrightarrow0
$$
as $j\to\infty$. Thus, $\mu_R$ is a vanishing Carleson
measure for $A^2(\Omega)$. By Theorem \ref{thm:compact},
$T_{\mu_R}$ is compact on $A^2(\Omega)$. Since $\mu=\mu_R+\nu_R$, it follows from
\eqref{eq:Toeplitz-form} that
$$
T_\mu=T_{\mu_R}+T_{\nu_R}.
$$
Then by \eqref{eq:norm-identity}, we have
\begin{equation}\label{eq:ess-cut}
\|T_\mu\|_e
\le
\|T_\mu-T_{\mu_R}\|
=
\|T_{\nu_R}\|
\lesssim
\sup_{z\in\Omega}\widehat{(\nu_R)}_r(z).
\end{equation}
We claim that
\begin{equation}\label{eq:ess-tail}
\sup_{z\in\Omega}\widehat{(\nu_R)}_r(z)
\le
\sup_{d_\Omega(o,z)>R-r}\widehat{\mu}_r(z).
\end{equation}
Indeed, since $\nu_R\le\mu$, we have
$$
\widehat{(\nu_R)}_r(z)\le\widehat{\mu}_r(z),
\qquad z\in\Omega.
$$
If $d_\Omega(o,z)\le R-r$, then for every
$w\in B_\Omega(z,r)$, the triangle inequality gives
$$
d_\Omega(o,w)
\le d_\Omega(o,z)+d_\Omega(z,w)<R.
$$
This implies $B_\Omega(z,r)\subset D_R$, and hence
$$
\widehat{(\nu_R)}_r(z)
=
\int_{B_\Omega(z,r)}K_\Omega(w,w)\,d\nu_R(w)
=0.
$$
Therefore, we have
\begin{align*}
\sup_{z\in\Omega}\widehat{(\nu_R)}_r(z)=\sup_{d_\Omega(o,z)>R-r}\widehat{(\nu_R)}_r(z)\le
\sup_{d_\Omega(o,z)>R-r}\widehat{\mu}_r(z),
\end{align*}
which proves \eqref{eq:ess-tail}. Combining \eqref{eq:ess-cut} and \eqref{eq:ess-tail},
we obtain
\begin{equation}\label{eq:ess-upper1}
\|T_\mu\|_e
\lesssim
\sup_{d_\Omega(o,z)>R-r}\widehat{\mu}_r(z),
\qquad R>r,
\end{equation}
where the implicit constant is independent of $R$ and $\mu$. Since the closed Bergman balls centered at $o$ form a
compact exhaustion of $\Omega$, we have $d_\Omega(o,z)\to\infty$ if and only if $z\to\partial\Omega$. Letting $R\to\infty$ in
\eqref{eq:ess-upper1}, we obtain
\begin{equation}\label{eq:ess-upper2}
\begin{split}
\|T_\mu\|_e
&\lesssim
\lim_{R\to\infty}
\sup_{d_\Omega(o,z)>R-r}\widehat{\mu}_r(z)\\
&=
\limsup_{z\to\partial\Omega}\widehat{\mu}_r(z).
\end{split}
\end{equation}
Combining \eqref{eq:ess-berezin-low},
\eqref{eq:ess-local-low}, and \eqref{eq:ess-upper2},
we conclude that
$$
\|T_\mu\|_e
\lesssim
\limsup_{z\to\partial\Omega}\widehat{\mu}_r(z)
\lesssim
\limsup_{z\to\partial\Omega}\mathcal B_\mu(z)
\le
\|T_\mu\|_e.
$$
This completes the proof.
\end{proof}

Under an additional assumption on the Bergman kernel,
the essential norm of $T_\mu$ can also be described in
terms of the usual averaging function of $\mu$.

\begin{corollary}\label{cor:ess-average}
Let $\mu$ be a finite positive Carleson measure for
$A^2(\Omega)$. Suppose that $\log K_\Omega(z,z)$
has self-bounded gradient. Then, for each sufficiently
small $r>0$,
$$
\|T_\mu\|_e
\asymp
\limsup_{z\to\partial\Omega}
\frac{\mu(B_\Omega(z,r))}{v(B_\Omega(z,r))}.
$$
The constants involved depend only on $\Omega$ and $r$.
\end{corollary}

\begin{proof}
Since $\log K_\Omega(z,z)$ has self-bounded gradient,
it follows from Theorem 9.1 in \cite{Az2023} that, for
each sufficiently small $r>0$,
$$
K_\Omega(w,w)\asymp K_\Omega(z,z),
\qquad w\in B_\Omega(z,r),
$$
and
$$
K_\Omega(z,z)\asymp\frac{1}{v(B_\Omega(z,r))}.
$$
Then we obtain
\begin{align*}
\widehat{\mu}_r(z)=\int_{B_\Omega(z,r)}K_\Omega(w,w)\,d\mu(w)\asymp K_\Omega(z,z)\mu(B_\Omega(z,r))\asymp\frac{\mu(B_\Omega(z,r))}{v(B_\Omega(z,r))}.
\end{align*}
The desired conclusion now follows from Theorem
\ref{thm:essential}.
\end{proof}

\section{Schatten-class Toeplitz operators}\label{sec:schatten}

In this section, we characterize Toeplitz operators belonging to the Schatten classes in terms of the local masses and the Berezin transforms of their measure symbols. We first recall some facts about Schatten class operators.

Let $H$ be a separable Hilbert space and let $A$ be a compact operator on $H$. The singular values of $A$, denoted by $\{s_j(A)\}_{j\ge1}$, are the eigenvalues of the positive operator
$$
|A|=(A^*A)^{1/2},
$$
counted with multiplicity and arranged in nonincreasing order. For $1\le p<\infty$, the Schatten class $S_p(H)$ consists of all compact operators $A$ on $H$ for which
$$
\|A\|_{S_p}=\left(\sum_{j\ge1}s_j(A)^p\right)^{1/p}<\infty.
$$
If $A$ is positive and compact, then the spectral theorem gives
$$
Af=\sum_j s_j(A)\langle f,e_j\rangle_H e_j,\qquad f\in H,
$$
where $\{e_j\}$ is an orthonormal family of eigenvectors corresponding to the nonzero eigenvalues of $A$. In this case, the singular values of $A$ coincide with its nonnegative eigenvalues.

For a positive bounded operator $A$ on $H$, its trace is defined by
$$
\operatorname{tr}(A)=\sum_{j\ge1}\langle Ae_j,e_j\rangle_H,
$$
where $\{e_j\}_{j\ge1}$ is any orthonormal basis of $H$. The sum is independent of the choice of the orthonormal basis and may be infinite. A positive bounded operator $A$ belongs to the trace class $S_1(H)$ if and only if $\operatorname{tr}(A)<\infty$. More generally, if $A\in S_1(H)$, then
$$
\operatorname{tr}(A)=\sum_{j\ge1}\langle Ae_j,e_j\rangle_H,
$$
where the series converges absolutely and its sum is independent of the choice of the orthonormal basis. Moreover,
$$
\|A\|_{S_1}=\operatorname{tr}(|A|).
$$
In particular, if $A\ge0$ belongs to $S_p(H)$, then
$$
\|A\|_{S_p}^p=\operatorname{tr}(A^p).
$$

We shall use the measure
$$
d\lambda_\Omega(z)=K_\Omega(z,z)\,dv(z).
$$
By Proposition 3.12 in \cite{Az2023}, this measure is uniformly comparable to the Riemannian volume measure induced by the Bergman metric. We first establish the following volume estimate.

\begin{lemma}\label{lem:volume}
For each fixed $R>0$, there exist constants $0<c_R\le C_R<\infty$ such that
\begin{equation*}\label{eq:ball-volume}
c_R\le\lambda_\Omega(B_\Omega(z,R))\le C_R,
\qquad z\in\Omega.
\end{equation*}
\end{lemma}

\begin{proof}
Let $V_\Omega$ denote the volume measure induced by the Bergman metric $g_\Omega$. Since the Ricci curvature
of $g_\Omega$ is bounded from below, it follows from the Bishop--Gromov volume comparison theorem that
there exists a constant $C_R'>0$ such that
$$
V_\Omega(B_\Omega(z,R))\le C_R',
\qquad z\in\Omega.
$$
On the other hand, since the injectivity radius of $g_\Omega$ is uniformly bounded away from zero, by Proposition 14 in \cite{Croke}, for a sufficiently small fixed $s\in(0,R)$, there exists a constant $c_s'>0$ such that
$$
V_\Omega(B_\Omega(z,R))\ge V_\Omega(B_\Omega(z,s))\ge c_s',\qquad z\in\Omega.
$$
Since $d\lambda_\Omega$ is uniformly comparable to $dV_\Omega$, the desired estimate follows. The proof is completed.
\end{proof}

The following lemma shows that the normalized Bergman kernels associated with an $r$-lattice form a Bessel sequence in $A^2(\Omega)$.

\begin{lemma}\label{lem:bessel}
Let $\{a_j\}_{j\ge1}$ be an $r$-lattice in $\Omega$, where $r>0$ is sufficiently small. Then we have
\begin{equation*}\label{eq:bessel}
\sum_{j\ge1}|\langle f,k_{a_j}\rangle_{A^2(\Omega)}|^2
=\sum_{j\ge1}\frac{|f(a_j)|^2}{K_\Omega(a_j,a_j)}
\le C_r N_r\|f\|_{A^2(\Omega)}^2
\end{equation*}
for all $f\in A^2(\Omega)$, where $C_r$ and $N_r$ are defined in Lemma \ref{le1} and Lemma \ref{le2}.
\end{lemma}
\begin{proof}
By Lemma \ref{le1}, we have
$$
\frac{|f(a_j)|^2}{K_\Omega(a_j,a_j)}\leq C_r\int_{B_\Omega(a_j,r)}|f(w)|^2\,dv(w).
$$
for all $f\in A^2(\Omega)$, where $C_r$ is defined in Lemma \ref{le1}. Using the reproducing property of the Bergman kernel and Lemma \ref{le2}, we obtain
\begin{align*}
\sum_{j\ge1}|\langle f,k_{a_j}\rangle_{A^2(\Omega)}|^2
&=\sum_{j\ge1}\frac{|f(a_j)|^2}{K_\Omega(a_j,a_j)}\\
&\leq C_r\sum_{j\ge1}\int_{B_\Omega(a_j,r)}|f(w)|^2\,dv(w)\\
&\leq C_r N_r\int_\Omega|f(w)|^2\,dv(w)=C_r N_r\|f\|_{A^2(\Omega)}^2,
\end{align*}
where $N_r$ is defined in Lemma \ref{le2}. The proof is completed.
\end{proof}

\begin{remark}\label{operator}
Let $\{a_j\}_{j\ge1}$ be an $r$-lattice in $\Omega$ and let $\{e_j\}_{j\ge1}$ be the standard orthonormal basis of $\ell^2$, where $r>0$ is sufficiently small. By Lemma \ref{lem:bessel}, the operator
$$
R:A^2(\Omega)\longrightarrow\ell^2,\qquad Rf=(\langle f,k_{a_j}\rangle_{A^2(\Omega)})_{j\ge1},
$$
is bounded. Hence, its adjoint $S=R^*:\ell^2\longrightarrow A^2(\Omega)$ is bounded and satisfies
$$
Se_j=k_{a_j},\qquad j\ge1.
$$
Moreover, $\|S\|=\|R\|\le(C_rN_r)^{1/2}$. The operator $S$ will be used in the proof of Theorem \ref{thm:schatten}.
\end{remark}

For a bounded operator $A$ on $A^2(\Omega)$, its Berezin transform is
defined by
$$\widetilde A(z)=\langle Ak_z,k_z\rangle_{A^2(\Omega)},\qquad z\in\Omega.$$
We next establish a local estimate for the Berezin transforms of positive
operators and positive measures.

\begin{lemma}\label{lem:berezin-submean}
For each sufficiently small $r>0$, there exists a constant $C_r>0$, which is defined in Lemma \ref{le1}, such that the following statements hold:
\begin{enumerate}
\item[(1)] If $A$ is a bounded positive operator on $A^2(\Omega)$, then
\begin{equation}\label{eq:operator-submean}
\widetilde A(z)\le C_r\int_{B_\Omega(z,r)}\widetilde A(w)\,d\lambda_\Omega(w),
\qquad z\in\Omega.
\end{equation}
\item[(2)] If $\mu$ is a finite positive Borel measure on $\Omega$, then
$$\mathcal B_\mu(z)\le C_r\int_{B_\Omega(z,r)}\mathcal B_\mu(w)\,d\lambda_\Omega(w),
\qquad z\in\Omega.$$
Moreover, if $\mathcal B_\mu\in L^p(\Omega,d\lambda_\Omega)$ for some
$1\le p<\infty$, then $\mathcal B_\mu(z)<\infty$ for every $z\in\Omega$.
\end{enumerate}
\end{lemma}
\begin{proof}
(1) Let $\{e_j\}_{j\ge1}$ be an orthonormal basis of $A^2(\Omega)$ and set $g_j=A^{1/2}e_j$. For each positive integer $N$, define
$$u_N(w)=\sum_{j=1}^N|g_j(w)|^2.$$
Since $\log u_N$ is plurisubharmonic, Lemma \ref{le1} implies that
\begin{equation}\label{eq:finite-submean}
u_N(z)\le C_r K_\Omega(z,z)\int_{B_\Omega(z,r)}u_N(w)\,dv(w),\qquad z\in\Omega.
\end{equation}
where $C_r$ is defined in Lemma \ref{le1}. By the reproducing property, the self-adjointness of $A^{1/2}$, and
Parseval's identity, we have
\begin{equation*}\label{oy1}
\begin{split}
\sum_{j\ge1}|g_j(z)|^2
&=\sum_{j\ge1}|\langle A^{1/2}e_j,K_\Omega(\cdot,z)\rangle_{A^2(\Omega)}|^2=\sum_{j\ge1}|\langle e_j,A^{1/2}K_\Omega(\cdot,z)\rangle_{A^2(\Omega)}|^2\\
&=\|A^{1/2}K_\Omega(\cdot,z)\|_{A^2(\Omega)}^2=K_\Omega(z,z)\langle Ak_z,k_z\rangle_{A^2(\Omega)}=K_\Omega(z,z)\widetilde A(z).
\end{split}
\end{equation*}
Letting $N\to\infty$ in \eqref{eq:finite-submean} and applying the monotone convergence theorem, we obtain
$$
K_\Omega(z,z)\widetilde A(z)\le C_rK_\Omega(z,z)\int_{B_\Omega(z,r)}K_\Omega(w,w)\widetilde A(w)\,dv(w).
$$
Dividing both sides by $K_\Omega(z,z)$ gives \eqref{eq:operator-submean}.

(2) For fixed $w\in\Omega$, applying Lemma \ref{le1} to $|K_\Omega(\cdot,w)|^2$ gives
$$
|K_\Omega(z,w)|^2\le C_r K_\Omega(z,z)\int_{B_\Omega(z,r)}|K_\Omega(\eta,w)|^2\,dv(\eta),
$$
where $C_r$ is defined in Lemma \ref{le1}. By dividing both sides by $K_\Omega(z,z)$, we obtain
$$
|k_z(w)|^2\le C_r\int_{B_\Omega(z,r)}|k_\eta(w)|^2\,d\lambda_\Omega(\eta).
$$
Integrating with respect to $\mu$ and applying Tonelli's theorem to the nonnegative integrand, we have
\begin{align*}
\mathcal B_\mu(z)
&=\int_\Omega|k_z(w)|^2\,d\mu(w)\\
&\le C_r\int_\Omega\int_{B_\Omega(z,r)}
|k_\eta(w)|^2\,d\lambda_\Omega(\eta)\,d\mu(w)\\
&=C_r\int_{B_\Omega(z,r)}\left(\int_\Omega|k_\eta(w)|^2\,d\mu(w)\right)
d\lambda_\Omega(\eta)\\
&=C_r\int_{B_\Omega(z,r)}\mathcal B_\mu(\eta)\,d\lambda_\Omega(\eta).
\end{align*}
Finally, suppose $\mathcal B_\mu\in L^p(\Omega,d\lambda_\Omega)$ for $1\le p<\infty$. By H\"older's inequality and Lemma \ref{lem:volume},
\begin{align*}
\mathcal B_\mu(z)
&\lesssim\lambda_\Omega(B_\Omega(z,r))^{1-1/p}
\left(\int_{B_\Omega(z,r)}\mathcal B_\mu(w)^p\,d\lambda_\Omega(w)\right)^{1/p}\\
&\lesssim\|\mathcal B_\mu\|_{L^p(\Omega,d\lambda_\Omega)}<\infty.
\end{align*}
The proof is completed.
\end{proof}

\begin{lemma}\label{lem:berezin-schatten23}
Let $1\le q<\infty$ and let $A$ be a positive operator in
$S_q(A^2(\Omega))$. Then
$$\int_\Omega\widetilde A(z)^q\,d\lambda_\Omega(z)
\le\operatorname{tr}(A^q)=\|A\|_{S_q}^q.$$
\end{lemma}
\begin{proof}
Since $A$ is positive and compact, the spectral theorem gives an orthonormal family of eigenvectors corresponding to its nonzero
eigenvalues. Completing this family by an orthonormal basis of $\ker A$, we obtain an orthonormal basis $\{e_j\}_{j\ge1}$ of $A^2(\Omega)$ and nonnegative numbers $\{s_j\}_{j\ge1}$ such that
$$
Ae_j=s_je_j,\qquad j\ge1,
$$
where $s_j=0$ if $e_j\in\ker A$. Since $A\in S_q(A^2(\Omega))$, we have
$$
 \sum_{j\ge1}s_j^q=\operatorname{tr}(A^q)=\|A\|_{S_q}^q<\infty.
$$
For each $z\in\Omega$, Parseval's identity gives
$$\sum_{j\ge1}|\langle k_z,e_j\rangle_{A^2(\Omega)}|^2=\|k_z\|_{A^2(\Omega)}^2=1.$$
Since $t\mapsto t^q$ is convex on $[0,\infty)$,  it follows from Jensen's inequality that
\begin{align*}
\widetilde A(z)^q=\left(\sum_{j\ge1}s_j|\langle k_z,e_j\rangle_{A^2(\Omega)}|^2\right)^q\le\sum_{j\ge1}s_j^q|\langle k_z,e_j\rangle_{A^2(\Omega)}|^2.
\end{align*}
By the reproducing property of the Bergman kernel, we obtain
$$
|\langle k_z,e_j\rangle_{A^2(\Omega)}|^2=\frac{|e_j(z)|^2}{K_\Omega(z,z)}.
$$
Hence, it implies
$$
\int_\Omega|\langle k_z,e_j\rangle_{A^2(\Omega)}|^2\,d\lambda_\Omega(z)=\int_\Omega|e_j(z)|^2\,dv(z)=1.
$$
Together with Tonelli's theorem, it yields
\begin{align*}
\int_\Omega\widetilde A(z)^q\,d\lambda_\Omega(z)
&\le\int_\Omega\sum_{j\ge1}s_j^q|\langle k_z,e_j\rangle_{A^2(\Omega)}|^2\,d\lambda_\Omega(z)\\
&=\sum_{j\ge1}s_j^q\int_\Omega|\langle k_z,e_j\rangle_{A^2(\Omega)}|^2\,d\lambda_\Omega(z)\\
&=\sum_{j\ge1}s_j^q=\operatorname{tr}(A^q)=\|A\|_{S_q}^q.
\end{align*}
The proof is completed.
\end{proof}

The following trace identity will be used in the proof of the sufficiency
part of Theorem \ref{thm:schatten}.

\begin{lemma}\label{lem:trace-finite}
Let $\mu$ be a Carleson measure for $A^2(\Omega)$. Then, for every positive
finite-rank operator $A$ on $A^2(\Omega)$,
\begin{equation}\label{eq:trace-finite}
\operatorname{tr}(T_\mu A)=\int_\Omega K_\Omega(z,z)\widetilde A(z)\,d\mu(z).
\end{equation}
\end{lemma}
\begin{proof}
The assertion is trivial if $A=0$. Suppose that $A$ has rank $N\ge1$. There exist an orthonormal family $\{e_1,\ldots,e_N\}$ in $A^2(\Omega)$
and positive numbers $s_1,\ldots,s_N$ such that
$$Af=\sum_{j=1}^Ns_j\langle f,e_j\rangle_{A^2(\Omega)}e_j,
\qquad f\in A^2(\Omega).$$
Completing this family by an orthonormal basis of $\ker A$, we obtain
an orthonormal basis $\{e_j\}_{j\ge1}$ satisfying
$$Ae_j=\begin{cases}s_je_j,&1\le j\le N,\\0,&j>N.\end{cases}$$
Since $\mu$ is a Carleson measure, $T_\mu$ is bounded. Thus, $T_\mu A$ has finite rank. Then we have
\begin{equation}\label{cw12341}\begin{split}
\operatorname{tr}(T_\mu A)&=\sum_{j\ge1}\langle T_\mu Ae_j,e_j\rangle_{A^2(\Omega)}=\sum_{j=1}^Ns_j\langle T_\mu e_j,e_j\rangle_{A^2(\Omega)}\\
&=\sum_{j=1}^Ns_j\int_\Omega|e_j(z)|^2\,d\mu(z)=\int_\Omega\left(\sum_{j=1}^Ns_j|e_j(z)|^2\right)d\mu(z).
\end{split}\end{equation}
 On the other hand, the spectral decomposition of $A$ and the reproducing property of the Bergman kernel give
\begin{align*}
\widetilde A(z)=\langle Ak_z,k_z\rangle_{A^2(\Omega)}=\sum_{j=1}^Ns_j|\langle k_z,e_j\rangle_{A^2(\Omega)}|^2=\frac{1}{K_\Omega(z,z)}\sum_{j=1}^Ns_j|e_j(z)|^2.
\end{align*}
Substituting this into (\ref{cw12341}), we obtain \eqref{eq:trace-finite}.
\end{proof}

We shall also need the following consequence of Schatten duality.

\begin{lemma}\label{lem:positive-dual}
Let $1<p<\infty$ and $q=p/(p-1)$. Suppose that $T$ is a bounded positive
operator on $A^2(\Omega)$ and that there exists a constant $M>0$ such that
\begin{equation}\label{eq:positive-test}
\operatorname{tr}(TA)\le M\|A\|_{S_q}
\end{equation}
for every positive finite-rank operator $A$ on $A^2(\Omega)$.
Then $T\in S_p(A^2(\Omega))$ and $\|T\|_{S_p}\le M$.
\end{lemma}
\begin{proof}
Let $\{e_j\}_{j\ge1}$ be an orthonormal basis of $A^2(\Omega)$ and let
$P_N$ denote the orthogonal projection onto $\operatorname{span}\{e_1,\ldots,e_N\}$.
Set $T_N=P_NTP_N$. Since $T\ge0$, we have
$$\langle T_Nf,f\rangle_{A^2(\Omega)}=\langle TP_Nf,P_Nf\rangle_{A^2(\Omega)}\ge0$$
for every $f\in A^2(\Omega)$. Thus, $T_N$ is a positive finite-rank operator.
By finite-dimensional Schatten duality,
$$\|T_N\|_{S_p}=\sup\{\operatorname{tr}(T_NA): A\ge0,\ A=P_NAP_N,\ \|A\|_{S_q}\le1\}.$$
Indeed, the Schatten H\"older inequality gives the upper bound for the
supremum. When $T_N\ne0$, equality is attained by taking
$$
A=\frac{T_N^{p-1}}{\|T_N\|_{S_p}^{p-1}}.
$$
For every $A$ in the above supremum, we have $P_NA=AP_N=A$. Hence, by cyclicity of the trace, we have
$$\operatorname{tr}(T_NA)=\operatorname{tr}(P_NTA)
=\operatorname{tr}(TAP_N)=\operatorname{tr}(TA).$$
It follows from \eqref{eq:positive-test} that
$\operatorname{tr}(T_NA)\le M\|A\|_{S_q}\le M$. Taking the supremum gives
\begin{equation}\label{eq:uniform-compressions}
\|T_N\|_{S_p}\le M,\qquad N\ge1.
\end{equation}
Since $1<p<\infty$, the Schatten space $S_p(A^2(\Omega))$ is reflexive.
Thus, after passing to a subsequence, we may assume that $T_{N_k}$ converges
weakly in $S_p(A^2(\Omega))$ to some $B\in S_p(A^2(\Omega))$. By weak
lower semicontinuity and (\ref{eq:uniform-compressions}), we obtain
$$\|B\|_{S_p}\le\liminf_{k\to\infty}\|T_{N_k}\|_{S_p}\le M.$$
On the other hand, since $P_N\to I$ strongly and $T$ is bounded, we get
\begin{align*}
\|T_Nf-Tf\|_{A^2(\Omega)}&\le\|P_NT(P_Nf-f)\|_{A^2(\Omega)}+\|(P_N-I)Tf\|_{A^2(\Omega)}\\
&\le\|T\|\|P_Nf-f\|_{A^2(\Omega)}+\|(P_N-I)Tf\|_{A^2(\Omega)}\longrightarrow0
\end{align*}
for every $f\in A^2(\Omega)$. For fixed $f,g\in A^2(\Omega)$, the linear functional
$$
C\longmapsto\langle Cf,g\rangle_{A^2(\Omega)}
$$
is continuous on $S_p(A^2(\Omega))$, since
$$
|\langle Cf,g\rangle_{A^2(\Omega)}|\le\|C\|_{S_p}\|f\|_{A^2(\Omega)}\|g\|_{A^2(\Omega)}.
$$
Hence, for every $f,g\in A^2(\Omega)$,
$$
\langle Bf,g\rangle=\lim_{k\to\infty}\langle T_{N_k}f,g\rangle=\langle Tf,g\rangle.
$$
Thus $B=T$, and it follows that $T\in S_p(A^2(\Omega))$ and
$\|T\|_{S_p}\le M$.
\end{proof}

We are now ready to characterize Schatten class Toeplitz operators in
terms of the sequence of local masses associated with an $r$-lattice.

\begin{theorem}\label{thm:schatten}
Let $\mu$ be a finite positive Borel measure on $\Omega$ and let
$1\le p<\infty$. For each sufficiently small $r>0$, the following
conditions are equivalent:
\begin{enumerate}
\item[(a)] $T_\mu\in S_p(A^2(\Omega))$;
\item[(b)] $\{\widehat{\mu}_r(a_j)\}_{j\ge1}\in\ell^p$ for some
$r$-lattice $\{a_j\}_{j\ge1}$ in $\Omega$;
\item[(c)] $\{\widehat{\mu}_r(a_j)\}_{j\ge1}\in\ell^p$ for every
$r$-lattice $\{a_j\}_{j\ge1}$ in $\Omega$.
\end{enumerate}
Moreover, for every $r$-lattice $\{a_j\}_{j\ge1}$ in $\Omega$, whenever
these conditions hold,
\begin{equation}\label{eq:Schatten-lattice-equivalence}
\|T_\mu\|_{S_p}^p\asymp\sum_{j\ge1}\widehat{\mu}_r(a_j)^p,
\end{equation}
where the implied constants depend only on $\Omega$, $p$ and $r$.
\end{theorem}
\begin{proof}
We first prove that (a) implies (c). Suppose that $T_\mu\in S_p(A^2(\Omega))$ and let $\{a_j\}_{j\ge1}$ be an arbitrary $r$-lattice in $\Omega$. By Remark \ref{operator}, there exists a bounded operator
$$S:\ell^2\longrightarrow A^2(\Omega),\qquad Se_j=k_{a_j},\quad j\ge1,$$
where $\{e_j\}_{j\ge1}$ denotes the standard orthonormal basis of $\ell^2$.
Set $A=S^*T_\mu S$. Since $T_\mu$ is positive, so is $A$. By the ideal
property of Schatten classes, $A\in S_p(\ell^2)$ and
\begin{equation}\label{eq:SstarTmuS-norm}
\|A\|_{S_p}\le\|S\|^2\|T_\mu\|_{S_p}.
\end{equation}
Moreover, for each $j\ge1$,
\begin{align*}
\langle Ae_j,e_j\rangle_{\ell^2}=\langle T_\mu Se_j,Se_j\rangle_{A^2(\Omega)}=\langle T_\mu k_{a_j},k_{a_j}\rangle_{A^2(\Omega)}
=\mathcal B_\mu(a_j).
\end{align*}
Since $p\ge1$, the convexity of $t\mapsto t^p$ on $[0,\infty)$ and
the spectral theorem give
$$\langle Ae_j,e_j\rangle_{\ell^2}^{\,p}\le\langle A^pe_j,e_j\rangle_{\ell^2}.$$
Summing over $j$, we obtain
\begin{align*}
\sum_{j\ge1}\mathcal B_\mu(a_j)^p=\sum_{j\ge1}\langle Ae_j,e_j\rangle_{\ell^2}^{\,p}\le\sum_{j\ge1}\langle A^pe_j,e_j\rangle_{\ell^2}=\operatorname{tr}(A^p)=\|A\|_{S_p}^p.
\end{align*}
Together with \eqref{eq:SstarTmuS-norm}, we have
\begin{equation}\label{eq:Berezin-lattice-necessary}
\sum_{j\ge1}\mathcal B_\mu(a_j)^p\le\|S\|^{2p}\|T_\mu\|_{S_p}^p.
\end{equation}
On the other hand, Lemma \ref{le4} gives
$$|k_z(w)|^2\asymp K_\Omega(w,w),\qquad w\in B_\Omega(z,r).$$
Then it implies
\begin{align*}
\widehat{\mu}_r(z)=\int_{B_\Omega(z,r)}K_\Omega(w,w)\,d\mu(w)\lesssim\int_{B_\Omega(z,r)}|k_z(w)|^2\,d\mu(w)\le\mathcal B_\mu(z).
\end{align*}
Combining this estimate with \eqref{eq:Berezin-lattice-necessary}, we obtain
\begin{equation}\label{eq:necessary-localmass}
\sum_{j\ge1}\widehat{\mu}_r(a_j)^p\lesssim\|T_\mu\|_{S_p}^p.
\end{equation}
Since the $r$-lattice was arbitrary, (c) holds. Clearly, (c) implies (b).

We next prove that (b) implies (a). Suppose that $\{a_j\}_{j\ge1}$ is an $r$-lattice in $\Omega$ such that
$$
\sum_{j\ge1}\widehat{\mu}_r(a_j)^p<\infty.
$$
In particular, we have
$$
\sup_{j\ge1}\widehat{\mu}_r(a_j)\le\left(\sum_{j\ge1}\widehat{\mu}_r(a_j)^p\right)^{1/p}<\infty.
$$
By Theorem \ref{thm:geometric-input}, $\mu$ is a Carleson measure for $A^2(\Omega)$. Then $T_\mu$ is a bounded positive
operator on $A^2(\Omega)$.

Suppose first that $1<p<\infty$ and set $q=p/(p-1)$. Let $A$ be an arbitrary positive finite-rank operator on $A^2(\Omega)$. Since the balls $\{B_\Omega(a_j,r)\}_{j\ge1}$ cover $\Omega$, Lemma \ref{lem:trace-finite}
implies that
\begin{align*}
\operatorname{tr}(T_\mu A)=\int_\Omega K_\Omega(w,w)\widetilde A(w)\,d\mu(w)\le\sum_{j\ge1}\int_{B_\Omega(a_j,r)}K_\Omega(w,w)\widetilde A(w)\,d\mu(w).
\end{align*}
For each $w\in B_\Omega(a_j,r)$, we have
$$
B_\Omega(w,r)\subset B_\Omega(a_j,2r).
$$
It follows from Lemma \ref{lem:berezin-submean} that
\begin{equation}\label{ct123}
\widetilde A(w)\lesssim\int_{B_\Omega(w,r)}\widetilde A(\eta)\,d\lambda_\Omega(\eta)\le\int_{B_\Omega(a_j,2r)}\widetilde A(\eta)\,d\lambda_\Omega(\eta).
\end{equation}
Hence, we have
\begin{align*}
&\int_{B_\Omega(a_j,r)}K_\Omega(w,w)\widetilde A(w)\,d\mu(w)\\
&\qquad\lesssim
\left(\int_{B_\Omega(a_j,r)}K_\Omega(w,w)\,d\mu(w)\right)
\int_{B_\Omega(a_j,2r)}\widetilde A(\eta)\,d\lambda_\Omega(\eta)\\
&\qquad=\widehat{\mu}_r(a_j)\int_{B_\Omega(a_j,2r)}
\widetilde A(\eta)\,d\lambda_\Omega(\eta).
\end{align*}
Together with (\ref{ct123}), it yields
\begin{equation}\label{eq:trace-tG}
\operatorname{tr}(T_\mu A)\lesssim\sum_{j\ge1}\widehat{\mu}_r(a_j)
\int_{B_\Omega(a_j,2r)}\widetilde A(\eta)\,d\lambda_\Omega(\eta).
\end{equation}
By H\"older's inequality and Lemma \ref{lem:volume}, we get
\begin{align*}
&\left(\int_{B_\Omega(a_j,2r)}\widetilde A(\eta)\,d\lambda_\Omega(\eta)\right)^q\\
&\quad\le\lambda_\Omega(B_\Omega(a_j,2r))^{q-1}
\int_{B_\Omega(a_j,2r)}\widetilde A(\eta)^q\,d\lambda_\Omega(\eta)\\
&\quad\lesssim\int_{B_\Omega(a_j,2r)}\widetilde A(\eta)^q\,d\lambda_\Omega(\eta).
\end{align*}
Summing over $j$ and using Lemma \ref{le2} and Tonelli's theorem, we obtain
\begin{align*}
&\sum_{j\ge1}\left(\int_{B_\Omega(a_j,2r)}
\widetilde A(\eta)\,d\lambda_\Omega(\eta)\right)^q\\
&\quad\lesssim\sum_{j\ge1}\int_{B_\Omega(a_j,2r)}
\widetilde A(\eta)^q\,d\lambda_\Omega(\eta)\\
&\quad=\int_\Omega\widetilde A(\eta)^q
\sum_{j\ge1}\mathbf1_{B_\Omega(a_j,2r)}(\eta)\,d\lambda_\Omega(\eta)\\
&\quad\lesssim\int_\Omega\widetilde A(\eta)^q\,d\lambda_\Omega(\eta)
\le\|A\|_{S_q}^q,
\end{align*}
where the last inequality follows from Lemma \ref{lem:berezin-schatten23}. Applying H\"older's inequality to \eqref{eq:trace-tG}, we have
\begin{align*}
\operatorname{tr}(T_\mu A)
&\lesssim\left(\sum_{j\ge1}\widehat{\mu}_r(a_j)^p\right)^{1/p}
\left(\sum_{j\ge1}\left(\int_{B_\Omega(a_j,2r)}
\widetilde A(\eta)\,d\lambda_\Omega(\eta)\right)^q\right)^{1/q}\\
&\lesssim\left(\sum_{j\ge1}\widehat{\mu}_r(a_j)^p\right)^{1/p}\|A\|_{S_q}.
\end{align*}
Since $A$ is arbitrary, Lemma \ref{lem:positive-dual} implies
$T_\mu\in S_p(A^2(\Omega))$ and
\begin{equation}\label{eq:sufficiency-p>1}
\|T_\mu\|_{S_p}^p\lesssim\sum_{j\ge1}\widehat{\mu}_r(a_j)^p.
\end{equation}

It remains to consider the case $p=1$. Suppose that $\sum_{j\ge1}\widehat{\mu}_r(a_j)<\infty$. Since the lattice balls cover
$\Omega$, we have
\begin{equation}\label{eq:kernel-integral-upper}
\begin{split}
\int_\Omega K_\Omega(z,z)\,d\mu(z)\le\sum_{j\ge1}\int_{B_\Omega(a_j,r)}K_\Omega(z,z)\,d\mu(z)=\sum_{j\ge1}\widehat{\mu}_r(a_j)<\infty.
\end{split}
\end{equation}
Let $\{e_k\}_{k\ge1}$ be an orthonormal basis of $A^2(\Omega)$. By the reproducing property of the Bergman kernel and Parseval's identity,
\begin{align*}
\sum_{k\ge1}|e_k(z)|^2=\sum_{k\ge1}|\langle e_k,K_\Omega(\cdot,z)\rangle_{A^2(\Omega)}|^2=\|K_\Omega(\cdot,z)\|_{A^2(\Omega)}^2=K_\Omega(z,z).
\end{align*}
Using Tonelli's theorem, we obtain
\begin{align*}
\sum_{k\ge1}\langle T_\mu e_k,e_k\rangle_{A^2(\Omega)}
&=\sum_{k\ge1}\int_\Omega|e_k(z)|^2\,d\mu(z)\\
&=\int_\Omega\sum_{k\ge1}|e_k(z)|^2\,d\mu(z)\\
&=\int_\Omega K_\Omega(z,z)\,d\mu(z)<\infty.
\end{align*}
Since $T_\mu$ is positive, $T_\mu\in S_1(A^2(\Omega))$ and
\begin{equation}\label{eq:S1-trace-formula}
\|T_\mu\|_{S_1}=\operatorname{tr}(T_\mu)=\int_\Omega K_\Omega(z,z)\,d\mu(z).
\end{equation}
Combining \eqref{eq:kernel-integral-upper} and \eqref{eq:S1-trace-formula}, we obtain
\begin{equation}\label{eq:S1-upper-lattice}
\|T_\mu\|_{S_1}\le\sum_{j\ge1}\widehat{\mu}_r(a_j).
\end{equation}
This proves that (b) implies (a) for all $1\le p<\infty$. The equivalence \eqref{eq:Schatten-lattice-equivalence} follows from
\eqref{eq:necessary-localmass} and \eqref{eq:sufficiency-p>1} when $1<p<\infty$, and from \eqref{eq:necessary-localmass} and
\eqref{eq:S1-upper-lattice} when $p=1$. The proof is completed.
\end{proof}

If $\log K_\Omega(z,z)$ has self-bounded gradient, then as in the proof of Corollary \ref{cor:ess-average}, we have
$$
\widehat{\mu}_r(z)\asymp\frac{\mu(B_\Omega(z,r))}{v(B_\Omega(z,r))}
$$
for each sufficiently small $r>0$. Combining this with Theorem \ref{thm:schatten}, we obtain the following corollary.

\begin{corollary}
Let $\mu$ be a finite positive Borel measure on $\Omega$ and let
$1\le p<\infty$. Suppose that $\log K_\Omega(z,z)$ has self-bounded gradient. Then, for each sufficiently small $r>0$, the following conditions are equivalent:
\begin{enumerate}
\item[(a)] $T_\mu\in S_p(A^2(\Omega))$;
\item[(b)] $\left\{\frac{\mu(B_{\Omega}(a_j,r))}{v(B_{\Omega}(a_j,r))}\right\}_{j\ge1}\in\ell^p$ for some
$r$-lattice $\{a_j\}_{j\ge1}$ in $\Omega$;
\item[(c)] $\left\{\frac{\mu(B_{\Omega}(a_j,r))}{v(B_{\Omega}(a_j,r))}\right\}_{j\ge1}\in\ell^p$ for every
$r$-lattice $\{a_j\}_{j\ge1}$ in $\Omega$.
\end{enumerate}
Moreover, for every $r$-lattice $\{a_j\}_{j\ge1}$ in $\Omega$, whenever
these conditions hold,
\begin{equation}
\|T_\mu\|_{S_p}^p\asymp\sum_{j\ge1}\left(\frac{\mu(B_{\Omega}(a_j,r))}{v(B_{\Omega}(a_j,r))}\right)^p,
\end{equation}
where the implied constants depend only on $\Omega$, $p$ and $r$.
\end{corollary}

The case $p=1$ of Theorem \ref{thm:schatten} gives the following characterization of trace-class Toeplitz operators, together with a formula for their traces.

\begin{corollary}\label{cor:trace}
Let $\mu$ be a finite positive Borel measure on $\Omega$. Then $T_\mu\in S_1(A^2(\Omega))$ if and only if
$$
\int_\Omega K_\Omega(z,z)\,d\mu(z)<\infty.
$$
Moreover, whenever these conditions hold,
$$
\|T_\mu\|_{S_1}=\operatorname{tr}(T_\mu)=\int_\Omega K_\Omega(z,z)\,d\mu(z).
$$
\end{corollary}
\begin{proof}
Suppose first that $\int_\Omega K_\Omega(z,z)\,d\mu(z)<\infty$. Let $\{a_j\}_{j\ge1}$ be an $r$-lattice in $\Omega$, where $r>0$
is sufficiently small. By Lemma \ref{le2} and Tonelli's theorem,
\begin{align*}
\sum_{j\ge1}\widehat{\mu}_r(a_j)
&=\sum_{j\ge1}\int_{B_\Omega(a_j,r)}K_\Omega(z,z)\,d\mu(z)\\
&=\int_\Omega K_\Omega(z,z)\sum_{j\ge1}
\mathbf1_{B_\Omega(a_j,r)}(z)\,d\mu(z)\\
&\lesssim\int_\Omega K_\Omega(z,z)\,d\mu(z)<\infty.
\end{align*}
It follows from Theorem \ref{thm:schatten} that $T_\mu\in S_1(A^2(\Omega))$. Conversely, suppose $T_\mu\in S_1(A^2(\Omega))$. The computation in the proof of Theorem \ref{thm:schatten} gives
$$
\int_\Omega K_\Omega(z,z)\,d\mu(z)=\operatorname{tr}(T_\mu)<\infty.
$$
The desired norm identity follows from the positivity of $T_\mu$. The proof is completed.
\end{proof}

We conclude this section with a characterization of Schatten class Toeplitz operators in terms of their Berezin transforms.

\begin{theorem}\label{cor:berezin-sch}
Let $\mu$ be a finite positive Borel measure on $\Omega$ and let $1\le p<\infty$. Then $T_\mu\in S_p(A^2(\Omega))$ if and only if $\mathcal B_\mu\in L^p(\Omega,d\lambda_\Omega)$. Moreover, whenever these conditions hold,
\begin{equation}\label{eq:three-sp}
\|T_\mu\|_{S_p}^p\asymp\int_\Omega\mathcal B_\mu(z)^p\,d\lambda_\Omega(z),
\end{equation}
where the implied constants depend only on $\Omega$ and $p$.
\end{theorem}
\begin{proof}
Suppose first that $T_\mu\in S_p(A^2(\Omega))$. Then $\mu$ is a Carleson measure. The form identity gives
$$
\mathcal B_\mu(z)=\langle T_\mu k_z,k_z\rangle_{A^2(\Omega)}=\widetilde{T_\mu}(z).
$$
Applying Lemma \ref{lem:berezin-schatten23} to $T_\mu$, we obtain
\begin{equation}\label{eq:berezin-upper}
\int_\Omega\mathcal B_\mu(z)^p\,d\lambda_\Omega(z)\le\|T_\mu\|_{S_p}^p.
\end{equation}
In particular, $\mathcal B_\mu\in L^p(\Omega,d\lambda_\Omega)$.

Conversely, suppose that $\mathcal B_\mu\in L^p(\Omega,d\lambda_\Omega)$. Fix a sufficiently small $r>0$ and an $r$-lattice $\{a_j\}_{j\ge1}$ in $\Omega$. By Lemma \ref{le4}, we have
\begin{align*}
\widehat{\mu}_r(z)=\int_{B_\Omega(z,r)}K_\Omega(w,w)\,d\mu(w)\lesssim\int_{B_\Omega(z,r)}|k_z(w)|^2\,d\mu(w)
\le\mathcal B_\mu(z).
\end{align*}
Together with Lemma \ref{lem:berezin-submean}, it yields
$$
\widehat{\mu}_r(a_j)\lesssim\int_{B_\Omega(a_j,r)}\mathcal B_\mu(w)\,d\lambda_\Omega(w).
$$
For $p>1$, applying H\"older's inequality and Lemma \ref{lem:volume}, we obtain
\begin{align*}
\widehat{\mu}_r(a_j)^p
&\lesssim\left(\int_{B_\Omega(a_j,r)}\mathcal B_\mu(w)\,d\lambda_\Omega(w)\right)^p\\
&\le\lambda_\Omega(B_\Omega(a_j,r))^{p-1}
\int_{B_\Omega(a_j,r)}\mathcal B_\mu(w)^p\,d\lambda_\Omega(w)\\
&\lesssim\int_{B_\Omega(a_j,r)}\mathcal B_\mu(w)^p\,d\lambda_\Omega(w).
\end{align*}
For $p=1$, the same estimate follows directly from the preceding local estimate. Summing over $j$ and using Lemma \ref{le2}, we have
\begin{align*}
\sum_{j\ge1}\widehat{\mu}_r(a_j)^p
&\lesssim\sum_{j\ge1}\int_{B_\Omega(a_j,r)}\mathcal B_\mu(w)^p\,d\lambda_\Omega(w)\\
&=\int_\Omega\mathcal B_\mu(w)^p\sum_{j\ge1}
\mathbf1_{B_\Omega(a_j,r)}(w)\,d\lambda_\Omega(w)\\
&\lesssim\int_\Omega\mathcal B_\mu(w)^p\,d\lambda_\Omega(w)<\infty.
\end{align*}
Thus, $\{\widehat{\mu}_r(a_j)\}_{j\ge1}\in\ell^p$. By Theorem
\ref{thm:schatten}, $T_\mu\in S_p(A^2(\Omega))$ and
\begin{equation}\label{eq:operator-from-berezin}
\begin{split}
\|T_\mu\|_{S_p}^p\lesssim\sum_{j\ge1}\widehat{\mu}_r(a_j)^p\lesssim\int_\Omega\mathcal B_\mu(w)^p\,d\lambda_\Omega(w).
\end{split}
\end{equation}
Combining \eqref{eq:berezin-upper} and \eqref{eq:operator-from-berezin}, we get \eqref{eq:three-sp}. The proof is completed.
\end{proof}

\medskip
\noindent\textbf{Acknowledgments.}  Wei Chen is supported by the National Natural Science Foundation of China (No.12601143) and Zhejiang Provincial Natural Science Foundation of China (No.LQN25A010015). Xiaomin Tang is supported by Zhejiang Provincial Natural Science Foundation of China (No. LZ24A010004).

\end{document}